\documentclass[11pt,reqno]{amsart}

\usepackage[T1]{fontenc}
\usepackage[utf8]{inputenc}
\usepackage{lmodern}
\usepackage[margin=1in]{geometry}
\usepackage{microtype}

\usepackage{amsmath,amssymb,mathtools}
\usepackage{amsthm}
\allowdisplaybreaks

\usepackage{tikz}
\usepackage{booktabs}
\usepackage{enumitem}
\usepackage{needspace}
\usepackage{xcolor}

\usepackage[colorlinks=true,
            linkcolor=blue!55!black,
            citecolor=blue!55!black,
            urlcolor=blue!55!black]{hyperref}
\usepackage[nameinlink,noabbrev]{cleveref}

\newtheorem{theorem}{Theorem}[section]
\newtheorem{lemma}[theorem]{Lemma}
\newtheorem{proposition}[theorem]{Proposition}
\newtheorem{corollary}[theorem]{Corollary}
\theoremstyle{definition}
\newtheorem{definition}[theorem]{Definition}
\theoremstyle{remark}
\newtheorem{remark}[theorem]{Remark}

\newcommand{\td}{\operatorname{td}}
\newcommand{\lin}{\chi_{\mathrm{lin}}}
\newcommand{\cen}{\chi_{\mathrm{cen}}}
\newcommand{\cart}{\mathbin{\square}}
\newcommand{\strong}{\mathbin{\boxtimes}}
\newcommand{\direct}{\mathbin{\times}}
\newcommand{\lex}{\mathbin{\circ}}
\newcommand{\crit}{\mathcal H}

\title[Linear Colourings and Treedepth of Graph Products]
{Linear Colourings and Treedepth of Graph Products}

\author{G.~H. Fath-Tabar$^1$ and S. Alikhani$^2$}
\address{$^1$Department of Pure Mathematics, Faculty of Mathematical Sciences,
University of Kashan, Kashan 87317-53153, Iran}
\email{fathtabar@kashanu.ac.ir}
\address{$^2$Department of Mathematical Sciences, Yazd University, 89195-741, Yazd, Iran}
\email{ alikhani@yazd.ac.ir}


\begin{document}

\begin{abstract}
We study linear colourings and treedepth in Cartesian, direct, strong, and
lexicographic products of finite graphs. A fibre-elimination recurrence
determines the treedepth of arbitrary graph substitutions and yields improved
upper bounds for all four products. For linear colourings, we establish an
exact substitution recurrence when every connected induced subgraph of the
base graph with at least two vertices has a dominating edge. This condition
extends the cograph case and includes every graph of treedepth at most three.
We also show that the treedepths of the two factors alone do not bound the
treedepth of any of the four products, even when both factors are stars.
Further results concern Hamiltonian lower bounds, critical-fragment packing
and transversals, and the effect of diagonal edges in strong products.
For rectangular grids, we give general bounds, an exact finite
characterisation, and verified values for eleven small instances. Finally,
we examine a strengthened factor-two inequality: it fails for unrestricted
Cartesian products, but holds for all ladders and for the lexicographic
products covered by our exactness criteria.
\end{abstract}

\maketitle

\section{Introduction}
Graph products provide a natural setting in which to compare colouring parameters with structural graph invariants. A Cartesian product retains copies of both factors, a direct product retains only simultaneous adjacencies, and a strong product combines these two edge sets. In a lexicographic product, adjacent vertices of the first factor are replaced by completely joined fibres. These distinctions are important when a colouring must control every path, rather than only individual edges. We use the terminology of the \emph{Handbook of Product Graphs} \cite{Hammack}.

\subsection{Historical background}
The notion now called treedepth has a long history in vertex ranking and recursive elimination. In a vertex ranking, a path joining two vertices of equal rank must contain a vertex of higher rank. Ne\v{s}et\v{r}il and Ossona de Mendez \cite{Nesetril} developed the connection between treedepth, subgraph colourings and homomorphism bounds. Their work places centred colourings within a broader theory of sparse graphs.

Graph products were already studied in the ranking literature before linear colourings became a separate subject. Chang, Kuo and Lin \cite{Chang} investigated minimal cut sets, ladders, cylindrical products and graph compositions. Alpert \cite{Alpert} derived exact rank numbers for particular grids and bounds for general grids. Chen \cite{Chen} subsequently studied four-row grids and strengthened estimates for larger rectangular and square grids. These papers concern vertex rankings, hence treedepth; their results do not automatically determine the linear chromatic number. They are nevertheless essential benchmarks for any new work on product colourings.

Kun, O'Brien, Pilipczuk and Sullivan \cite{Kun} introduced linear colouring as a relaxation of centred colouring and proved that the two parameters are polynomially related. In this setting a path needs a uniquely occurring colour, without an ordering requirement on the colours. The basic relation is
\begin{equation}\label{eq:basic}
\lin(G)\leq \cen(G)=\td(G).
\end{equation}
Bose, Dujmovi\'{c}, Houdrouge, Javarsineh and Morin \cite{Bose} proved a linear lower bound on the number of colours needed in square pseudogrids. Consequently, logarithmic bounds obtained only from Hamiltonian paths can be far from sharp for two-dimensional grids. Hilaire, Krnc, Milani\v{c} and Raymond \cite{Hilaire} established additional bounds and exact results for several graph classes, including complete multipartite graphs and complements of rook graphs (direct products of complete graphs). The latter examples are especially relevant here. More recently, Hodor and Micek \cite{HodorMicek} exhibited a superlinear separation between linear and centred colouring, ruling out a universal factor-two bound. Thus the relevant question is not whether the two parameters are always close, but which structural features of a graph product make them close.

The motivating study of $(4,6)$-fullerenes by Fath-Tabar \cite{FathTabar} uses Hamiltonian cycles, globally unique colours and graph separators. We adapt those arguments to graph products, explicitly distinguishing them from the product-specific results proved below.

\subsection{Purpose and contributions}
Our main structural result is an elimination recurrence for arbitrary graph substitutions. In the case of identical fibres, it yields an exact formula for the treedepth of the lexicographic product. The earlier ranking work \cite{Chang} already treats graph compositions; we give a self-contained derivation and use it to obtain a common improved estimate for all four products. For linear colourings, a join formula extends the complete-join observation of \cite{Hilaire}. We then use a dominating-edge argument to obtain an exact substitution recurrence on a strictly larger hereditary class of base graphs, without restricting the second factor.

We also prove that no function of the two factor treedepths alone bounds the treedepth of any of the four products, even when both factors are stars. This resolves the unrestricted version of the earlier additive-bound question. Further results quantify the possible effect of adding diagonal edges and sharpen critical-fragment transversals through vertex connectivity. The final sections consider grids, exact computations and three remaining research questions, including a sharper formulation of the remaining lexicographic characterisation problem. 

\Needspace{15\baselineskip}
\section{Preliminaries and definitions}
Throughout, all graphs are finite and simple. Both factors are assumed nonempty. For a graph $G$, write $V(G)$ and $E(G)$ for its vertex and edge sets.

\subsection{Linear and centred colourings}
\begin{definition}
A vertex colouring of $G$ is \emph{linear} if every nonempty simple path in $G$ contains a colour that occurs exactly once on that path. The minimum number of colours is $\lin(G)$.
\end{definition}

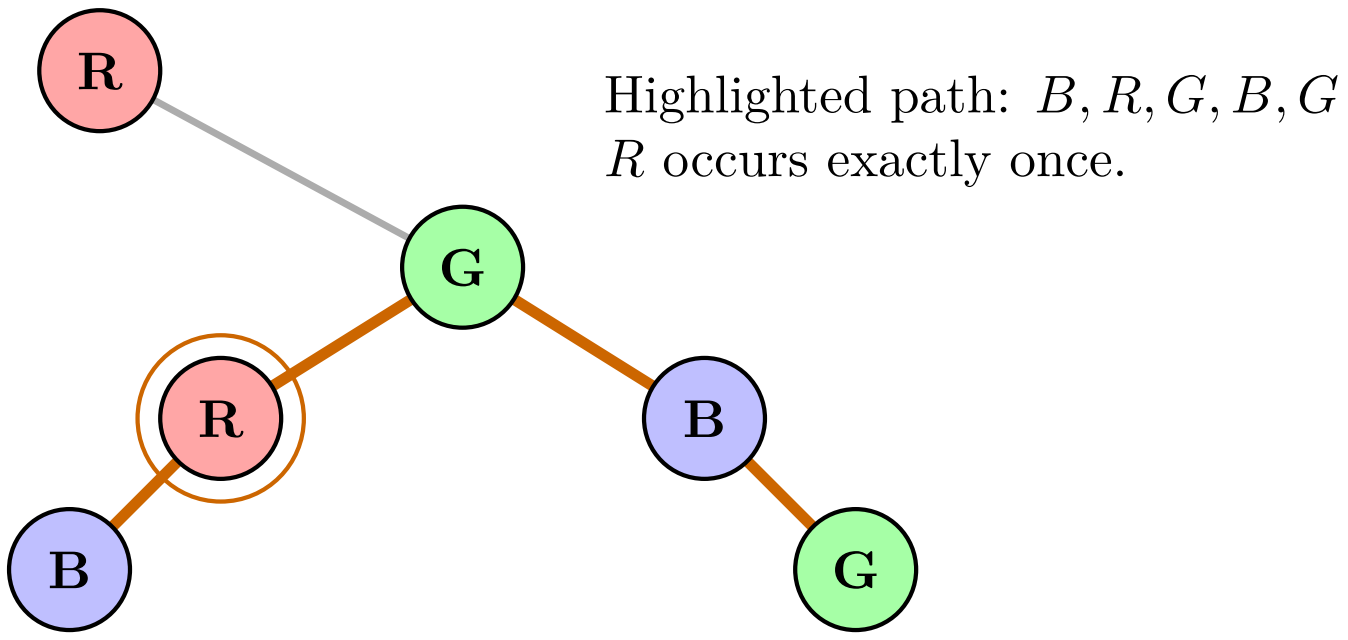
\begin{figure}[htbp]
\centering
\begin{tikzpicture}[vertex/.style={circle,draw=black,thick,minimum size=8mm,inner sep=0pt,font=\small\bfseries},scale=1]
\coordinate (a) at (-2.4,1.3); \coordinate (b) at (0,0);
\coordinate (c) at (-1.6,-1); \coordinate (d) at (1.6,-1);
\coordinate (e) at (-2.6,-2); \coordinate (f) at (2.6,-2);
\draw[gray!65,line width=1.3pt] (a)--(b);
\draw[orange!80!black,line width=2.1pt] (e)--(c)--(b)--(d)--(f);
\node[vertex,fill=red!35] at (a) {R};
\node[vertex,fill=green!35] at (b) {G};
\node[vertex,fill=red!35] at (c) {R};
\node[vertex,fill=blue!25] at (d) {B};
\node[vertex,fill=blue!25] at (e) {B};
\node[vertex,fill=green!35] at (f) {G};
\draw[orange!80!black,thick] (c) circle[radius=5.5mm];
\node[anchor=west,align=left,font=\small] at (0.8,0.9) {Highlighted path: $B,R,G,B,G$\\$R$ occurs exactly once.};
\end{tikzpicture}
\caption{Definition 2.1: a linear colouring that is not centred. Every simple path has a unique colour (paths on four or five vertices can be checked directly; shorter paths are properly coloured). On the highlighted path, red is unique. In the entire tree, however, each of the three colours appears twice.}
\label{fig:linear-def}
\end{figure}
\begin{definition}
A vertex colouring of $G$ is \emph{centred} if every nonempty connected subgraph contains a colour that occurs exactly once. The minimum number of colours is $\cen(G)$.
\end{definition}
\begin{figure}[htbp]
\centering
\begin{tikzpicture}[vertex/.style={circle,draw=black,thick,minimum size=8mm,inner sep=0pt,font=\small\bfseries},scale=1]
\coordinate (a) at (-2.4,1.3); \coordinate (b) at (0,0);
\coordinate (c) at (-1.6,-1); \coordinate (d) at (1.6,-1);
\coordinate (e) at (-2.6,-2); \coordinate (f) at (2.6,-2);
\draw[gray!65,line width=1.3pt] (a)--(b) (b)--(c)--(e) (b)--(d)--(f);
\node[vertex,fill=red!35] at (a) {R};
\node[vertex,fill=green!35] at (b) {G};
\node[vertex,fill=red!35] at (c) {R};
\node[vertex,fill=blue!25] at (d) {B};
\node[vertex,fill=blue!25] at (e) {B};
\node[vertex,fill=red!35] at (f) {R};
\draw[orange!80!black,thick] (b) circle[radius=5.5mm];
\node[anchor=west,align=left,font=\small] at (0.8,0.9) {Any connected subgraph\\through the centre contains\\the unique colour $G$.};
\end{tikzpicture}
\caption{Definition 2.2: a centred colouring of the same tree. Recolouring the rightmost leaf red makes the green colour of the branching vertex globally unique, without increasing the palette. A connected subgraph avoiding it lies in an isolated vertex or a two-vertex edge with distinct colours. Thus every connected subgraph has a unique colour.}
\label{fig:centred-def}
\end{figure}
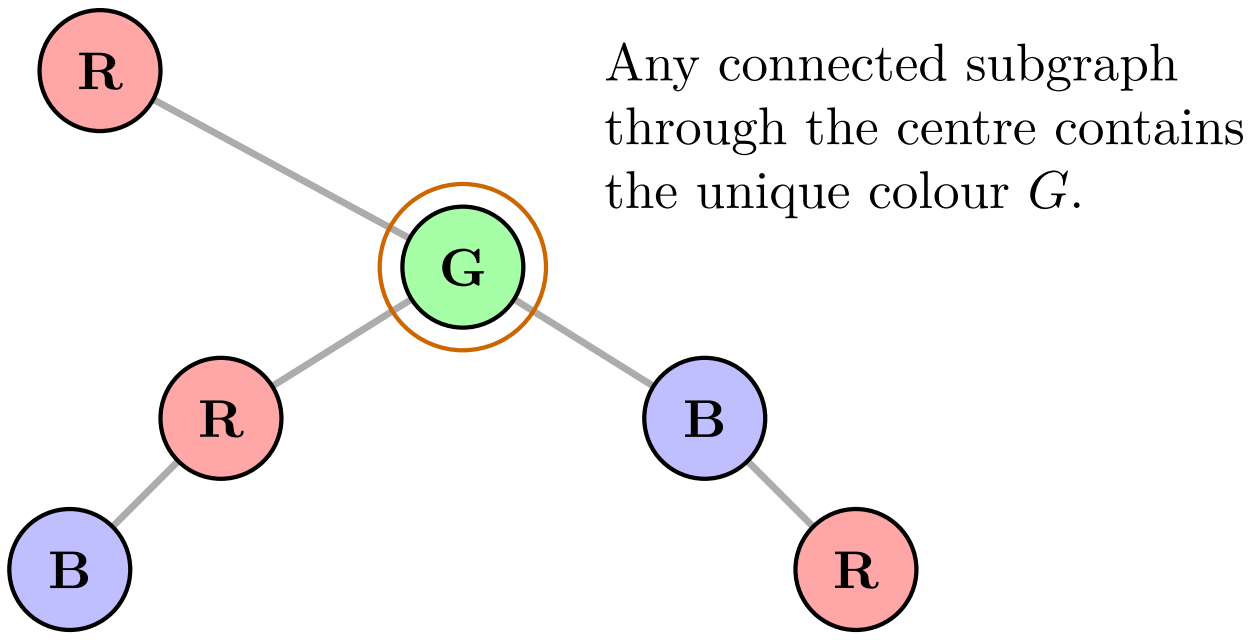
Centred colourings are equivalent, at the level of their minimum number of colours, to vertex rankings and rooted-forest representations of treedepth. In particular, $\cen(G)=\td(G)$. For a path $P_q$ on $q$ vertices,
\begin{equation}\label{eq:path}
\lin(P_q)=\td(P_q)=\left\lceil\log_2(q+1)\right\rceil,\qquad q\geq 1.
\end{equation}
We also use the deletion inequalities
\begin{equation}\label{eq:delete}
\lin(G)\leq |X|+\lin(G-X),\qquad
\td(G)\leq |X|+\td(G-X),
\end{equation}
valid for every $X\subseteq V(G)$, with both parameters set to zero on the empty graph. The first follows by giving each deleted vertex a fresh colour; the second follows by placing the deleted vertices in a chain above rooted forests for the remaining components.

\subsection{The four graph products}
Let $|V(G)|=m$ and $|V(H)|=n$. All four standard products have vertex set $V(G)\times V(H)$ and order $mn$. For distinct vertices $(u,x)$ and $(v,y)$, adjacency is defined as follows.
\begin{definition}
The \emph{Cartesian product} $G\cart H$ has adjacency if and only if either $u=v$ and $xy\in E(H)$, or $x=y$ and $uv\in E(G)$.
\end{definition}
\begin{definition}
The \emph{direct product} $G\direct H$ has adjacency if and only if $uv\in E(G)$ and $xy\in E(H)$.
\end{definition}
\begin{definition}
The \emph{strong product} $G\strong H$ has adjacency if and only if the two vertices are adjacent in the Cartesian or direct product.
\end{definition}
\begin{definition}
The \emph{lexicographic product} $G\lex H$ has adjacency if and only if $uv\in E(G)$, or $u=v$ and $xy\in E(H)$.
\end{definition}
The Cartesian, direct and strong products are symmetric up to isomorphism. The lexicographic product is generally not symmetric.

\subsection{Monotonicity}
\begin{lemma}\label{lem:mono}
If $J$ is a subgraph of $G$, then $\lin(J)\leq\lin(G)$ and $\td(J)\leq\td(G)$.
\end{lemma}
\begin{proof}
A linear colouring of $G$ remains linear when restricted to $J$, because every path in $J$ is also a path in $G$. The same restriction argument applies to centred colourings, and the equality $\cen=\td$ gives the second inequality.
\end{proof}
Both parameters are determined by the maximum over connected components: colours may be reused across different components.

\section{A general treedepth bound for graph products}
\begin{theorem}\label{thm:general}
Let $G$ and $H$ be nonempty graphs. For every $\star\in\{\square,\times,\boxtimes,\circ\}$,
\begin{equation}\label{eq:general}
\td(G\star H)\leq n\td(G).
\end{equation}
For the three symmetric products $\star\in\{\square,\times,\boxtimes\}$, we also have
\begin{equation}\label{eq:symmetric}
\td(G\star H)\leq\min\{n\td(G),m\td(H)\}.
\end{equation}
\end{theorem}
\begin{proof}
Let $\mathcal F$ be a rooted forest whose closure contains $G$ and whose height is $\td(G)$. For each vertex $u\in V(G)$, replace $u$ by a chain of $n$ vertices,
\[
(u,h_1),(u,h_2),\ldots,(u,h_n),
\]
where $h_1,\ldots,h_n$ are the vertices of $H$ in an arbitrary fixed order. Whenever $v$ is a child of $u$ in the original forest, attach the top of the chain corresponding to $v$ below the last vertex of the chain corresponding to $u$. The resulting forest has height at most $n\td(G)$.

Consider any edge between $(u,x)$ and $(v,y)$ in the product. If $u=v$, the two vertices belong to the same chain and are comparable. If $u\neq v$, every one of the four product definitions requires $uv\in E(G)$. Since the closure of $\mathcal F$ contains $G$, the vertices $u$ and $v$ are comparable in $\mathcal F$. All vertices of the ancestor chain are therefore comparable with all vertices of the descendant chain. Thus the closure of the new forest contains the product, proving \eqref{eq:general}. For the symmetric products, interchanging the factors and taking the minimum gives \eqref{eq:symmetric}.
\end{proof}
\begin{corollary}
For each of the four products,
\[
\lin(G\star H)\leq \td(G\star H)\leq n\td(G).
\]
\end{corollary}
\begin{remark}
The estimate is intentionally general. It need not be sharp, since the forest construction makes every pair of vertices in a fibre comparable even when the fibre itself is sparse. Improving this step is a natural direction for further work.
\end{remark}

\section{Exact elimination for graph substitutions}\label{sec:substitution}

The chain construction above treats every fibre as a clique. A more precise calculation is possible for lexicographic products and, more generally, for substitutions with unequal fibres.

\begin{definition}
Let $G$ be nonempty and let $\mathcal H=(H_v:v\in V(G))$ be a family of nonempty graphs on disjoint vertex sets. The substitution $G[\mathcal H]$ is obtained by replacing $v$ by $H_v$ and adding all edges between $H_u$ and $H_v$ whenever $uv\in E(G)$. Put $w_v=|V(H_v)|$ and $h_v=\td(H_v)$.
\end{definition}

\begin{theorem}\label{thm:substitution}
For each induced subgraph $A$ of $G$, write $d(A)=\td(A[\mathcal H|_{V(A)}])$. Then $d(\varnothing)=0$, and
\begin{equation}\label{eq:weightedrec}
d(A)=
\begin{cases}
h_v, & V(A)=\{v\},\\
\max_{C\in\mathcal C(A)}d(C), & A\text{ disconnected},\\
\displaystyle\min_{v\in V(A)}\{w_v+d(A-v)\}, & A\text{ connected},\ |V(A)|\geq2,
\end{cases}
\end{equation}
where $\mathcal C(A)$ denotes the connected components of $A$.
\end{theorem}
\begin{proof}
The empty, singleton and disconnected cases are immediate from the definition. Suppose that $A$ is connected and has at least two vertices. Deleting the entire fibre $H_v$ and applying \eqref{eq:delete} yields $d(A)\leq w_v+d(A-v)$ for every $v$.

For the reverse inequality, use the standard elimination recurrence for a connected graph $J$,
\[
\td(J)=1+\min_{x\in V(J)}\td(J-x).
\]
As long as every fibre of $A[\mathcal H]$ contains at least one surviving vertex, the remaining graph is connected: a path in $A$ lifts to a path through surviving fibres, and any two vertices in a single fibre can be joined through a surviving vertex in a neighbouring fibre. We may therefore follow an optimal sequence of single-vertex eliminations until the first fibre is emptied. Let $D$ be the set of vertices eliminated up to and including that step, and let $H_v$ be that first emptied fibre. Writing $J=A[\mathcal H]-D$, the exact recurrence gives
\[
d(A)=|D|+\td(J).
\]
The graph $J$ is obtained from $(A-v)[\mathcal H|_{V(A-v)}]$ by deleting precisely $|D|-w_v$ vertices. By \eqref{eq:delete},
\[
d(A-v)\leq |D|-w_v+\td(J).
\]
Combining the last two displays yields $d(A)\geq w_v+d(A-v)$, which is at least the minimum on the right-hand side of \eqref{eq:weightedrec}. This proves equality.
\end{proof}

The argument explains why, for this parameter, partial eliminations in other fibres cannot improve on an optimal strategy that empties one fibre at a time until the surviving base components are singletons.

\begin{corollary}[Exact lexicographic formula]\label{cor:lexexact}
For all nonempty graphs $G,H$, with $n=|V(H)|$,
\begin{equation}\label{eq:lexexact}
{\td(G\lex H)=n\bigl(\td(G)-1\bigr)+\td(H).}
\end{equation}
\end{corollary}
\begin{proof}
Set every fibre equal to $H$ in Theorem~\ref{thm:substitution}. The result follows by induction on $|V(G)|$. For a singleton the identity is immediate. For disconnected $G$, both sides are governed by a maximum over the base components. For connected $G$ of order at least two, every $G-v$ is nonempty, and the induction hypothesis gives
\begin{align*}
\td(G\lex H)
&=n+\min_v\td((G-v)\lex H)\\
&=n+\min_v\{n(\td(G-v)-1)+\td(H)\}\\
&=n(\td(G)-1)+\td(H).
\end{align*}
The last equality is the elimination recurrence for $G$.
\end{proof}
\begin{remark}
The ranking numbers of graph compositions are studied in \cite{Chang}. Corollary~\ref{cor:lexexact} is presented here with an independent proof through the more general substitution recurrence, rather than as an assertion of priority. It gives a precise answer to the lexicographic treedepth question posed in the earlier draft.
\end{remark}

\begin{corollary}\label{cor:improved}
For any of the four products,
\begin{equation}\label{eq:improved}
\td(G\star H)\leq n(\td(G)-1)+\td(H).
\end{equation}
For $\star\in\{\square,\times,\boxtimes\}$, the stronger symmetric form is
\begin{equation}\label{eq:improvedsym}
\td(G\star H)\leq\min\{n(\td(G)-1)+\td(H),\ m(\td(H)-1)+\td(G)\}.
\end{equation}
\end{corollary}
\begin{proof}
Every product considered is a spanning subgraph of $G\lex H$. Apply monotonicity and \eqref{eq:lexexact}. For symmetric products interchange the two factors. The improvement over the corresponding original bound is $n-\td(H)$ in the first orientation.
\end{proof}
For a complete second factor, $G\strong K_n=G\lex K_n$, so $\td(G\strong K_n)=n\td(G)$. In particular, the original multiplicative estimate is sharp in general.

\subsection{Exact linear colouring for joins and cograph factors}
For vertex-disjoint nonempty graphs $A,B$, their join $A\vee B$ is formed by adding every edge between the two vertex sets. We write $p$ for either $\lin$ or $\td$.
\begin{theorem}\label{thm:join}
For arbitrary nonempty graphs $A,B$,
\begin{equation}\label{eq:join}
p(A\vee B)=\min\{|V(A)|+p(B),\ |V(B)|+p(A)\}.
\end{equation}
More generally, for a join of $t\geq1$ nonempty graphs $A_1,\ldots,A_t$,
\[
p(A_1\vee\cdots\vee A_t)=\sum_{i=1}^{t}|V(A_i)|-\max_{1\leq i\leq t}\bigl(|V(A_i)|-p(A_i)\bigr).
\]
\end{theorem}
\begin{proof}
A linear colouring is proper, and therefore distinct join parts must have disjoint colour palettes. If two distinct parts both contain repeated colours, select vertices $a,a'$ of one repeated colour in the first and $b,b'$ of a repeated colour in the second. The path $a,b,a',b'$ contains no unique colour, a contradiction. This complete-join observation is also used in \cite{Hilaire}.

It follows that all but at most one join part are coloured injectively. If the exceptional part is $A_i$, the colouring uses at least $p(A_i)$ colours in it and exactly $|V(A_j)|$ colours in every other part. This gives the lower bound for $p=\lin$; for $p=\td$, apply the same reasoning to a centred colouring and use restriction to the exceptional part. The injective case satisfies the same bound. Conversely, colour one part optimally for the chosen parameter and assign every vertex outside it a fresh colour. A path (respectively a connected subgraph) meeting the outside has a unique colour there; otherwise the colouring is valid inside the chosen part. Optimising the choice of part proves both formulas.
\end{proof}

A cograph is a graph constructed from singletons by disjoint unions and joins. The following result permits an arbitrary graph in the second coordinate.
\begin{theorem}\label{thm:cograph}
If $G$ is a nonempty cograph and $H$ is any nonempty graph, then
\begin{equation}\label{eq:lexlinear}
{\lin(G\lex H)=n\bigl(\td(G)-1\bigr)+\lin(H).}
\end{equation}
In particular,
\[
\td(G\lex H)-\lin(G\lex H)=\td(H)-\lin(H).
\]
\end{theorem}
\begin{proof}
Proceed by induction on the construction of $G$. For $G=K_1$ the result holds because $K_1\lex H\cong H$. If $G=A\cup B$ is a disjoint union, then $(A\cup B)\lex H$ is the disjoint union of $A\lex H$ and $B\lex H$. Both parameters are computed by taking a maximum, so the induction hypothesis proves the formula.

If $G=A\vee B$, then $G\lex H=(A\lex H)\vee(B\lex H)$. Using the join formula and the induction hypothesis gives
\begin{align*}
\lin(G\lex H)
&=\min\{n|V(A)|+\lin(B\lex H),\ n|V(B)|+\lin(A\lex H)\}\\
&=n\bigl(\min\{|V(A)|+\td(B),\ |V(B)|+\td(A)\}-1\bigr)+\lin(H)\\
&=n(\td(G)-1)+\lin(H).
\end{align*}
This completes the induction. Subtracting from \eqref{eq:lexexact} gives the gap identity.
\end{proof}

\begin{corollary}\label{cor:multipartite}
Let $G$ be complete multipartite with part sizes $a_1,\ldots,a_t$, $a=\max_i a_i$ and $m=\sum_i a_i$. For either $p=\lin$ or $p=\td$,
\[
p(G\lex H)=n(m-a)+p(H).
\]
In particular, $p(K_m\lex H)=n(m-1)+p(H)$.
\end{corollary}
\begin{proof}
The base is a cograph, and $\td(G)=m-a+1$ by Theorem~\ref{thm:join} applied to independent parts. Substitute into \eqref{eq:lexexact} and \eqref{eq:lexlinear}.
\end{proof}

For example, $K_2\lex\overline{K_n}\cong K_{n,n}$ has both parameters equal to $n+1$, although $\td(\overline{K_n})=1$. Thus no bound for $\td(G\lex H)$ in terms of a fixed $G$ and $\td(H)$ alone can hold in general when $G$ has an edge. More precisely, for every such $G$, \eqref{eq:lexexact} shows that the growth in $n$ cannot be eliminated. This settles both the exact treedepth and the factor-order obstruction in the earlier lexicographic question.

\subsection{A larger exact class: bases with hereditary dominating edges}
\label{sec:dominating}
The cograph assumption can be weakened. The following argument also identifies a precise condition under which a full fibre can be removed in a linear colouring. An edge $uv$ of a graph $A$ is \emph{dominating} if $N_A[u]\cup N_A[v]=V(A)$, where $N_A[u]$ is the closed neighbourhood of $u$. Let $\mathcal D$ be the class of graphs in which every connected induced subgraph of order at least two has a dominating edge.

\begin{lemma}[Dominating-edge fibre lemma]\label{lem:domedge}
Let $A$ have a dominating edge $uv$, and let $\mathcal H=(H_x:x\in V(A))$ be any family of nonempty fibres. In every linear colouring of $A[\mathcal H]$, either all vertices of $H_u$ have globally unique colours or all vertices of $H_v$ have globally unique colours.
\end{lemma}
\begin{proof}
Suppose neither conclusion holds. Choose $a\in H_u$ and a distinct vertex $a'$ of the same colour, and choose $b\in H_v$ and a distinct vertex $b'$ of the same colour. A linear colouring is proper, and $a$ and $b$ are adjacent, so their colours differ. The four vertices are consequently distinct.

If $a'$ lies in $H_u$, it is adjacent to $b$. Otherwise its base vertex $x$ is not adjacent to $u$, because all edges between adjacent fibres are present and $a'$ has the colour of $a$. Since $uv$ is dominating, $x$ must be adjacent to $v$ (and $x\ne v$ by properness). Again $a'$ is adjacent to $b$. By the symmetric argument $b'$ is adjacent to $a$. Thus $a',b,a,b'$ is a simple path with two colours, each occurring twice. This contradicts linearity.
\end{proof}

\begin{theorem}[Exact linear substitution recurrence]\label{thm:domsub}
Let $G\in\mathcal D$ be nonempty and let $\mathcal H$ be any family of nonempty fibres. For induced subgraphs $A$ of $G$, put $L(A)=\lin(A[\mathcal H|_{V(A)}])$. Then
\[
L(A)=\begin{cases}
0,& A=\varnothing,\\
\lin(H_v),&V(A)=\{v\},\\
\max_{C\in\mathcal C(A)}L(C),&A\text{ disconnected},\\
\displaystyle\min_{v\in V(A)}\{w_v+L(A-v)\},&A\text{ connected},\ |V(A)|\geq2.
\end{cases}
\]
\end{theorem}
\begin{proof}
The first three cases follow from restriction and the disjoint-union rule. In the remaining case, assigning distinct fresh colours to every vertex of a fibre $H_v$ proves $L(A)\le w_v+L(A-v)$ for each $v$. Since $A\in\mathcal D$, it contains a dominating edge. Apply Lemma~\ref{lem:domedge} to an optimal linear colouring of $A[\mathcal H|_{V(A)}]$. Some endpoint fibre $H_z$ consists entirely of globally uniquely coloured vertices. Removing it deletes exactly $w_z$ colours, and the restriction to the remaining graph is linear. Therefore $L(A)\ge w_z+L(A-z)\ge\min_v\{w_v+L(A-v)\}$. This proves equality.
\end{proof}

\begin{theorem}[General upper bound and exactness on $\mathcal D$]\label{thm:domlex}
For all nonempty graphs $G,H$, with $n=|V(H)|$,
\begin{equation}\label{eq:universal-linear-upper}
\lin(G\lex H)\le n(\td(G)-1)+\lin(H).
\end{equation}
Consequently, for arbitrary nonempty $G,H$,
\[
\td(G\lex H)-\lin(G\lex H)\geq\td(H)-\lin(H).
\]
Equality in \eqref{eq:universal-linear-upper} holds whenever $G\in\mathcal D$. In that case,
\begin{equation}\label{eq:domgap}
\td(G\lex H)-\lin(G\lex H)=\td(H)-\lin(H).
\end{equation}
\end{theorem}
\begin{proof}
For the upper bound, use induction on the base order. The singleton case is immediate, and the disconnected case follows by taking a maximum over the base components. For a connected base of order at least two, choose $v$ with $\td(G-v)=\td(G)-1$. Give the $n$ vertices of $H_v$ fresh distinct colours, and apply induction to the remaining substitution. This gives
\[
\lin(G\lex H)\le n+\lin((G-v)\lex H)
\le n(\td(G)-1)+\lin(H).
\]
Subtracting the upper bound from \eqref{eq:lexexact} gives the stated general gap inequality.

If $G\in\mathcal D$, then the deletion recurrence is an equality by Theorem~\ref{thm:domsub}. In the identical-fibre case, induction gives
\begin{align*}
\lin(G\lex H)&=n+\min_v\lin((G-v)\lex H)\\
&=n+\min_v\{n(\td(G-v)-1)+\lin(H)\}\\
&=n(\td(G)-1)+\lin(H)
\end{align*}
for connected nonsingleton bases. The other cases are as before. Equation~\eqref{eq:domgap} follows from Corollary~\ref{cor:lexexact}.
\end{proof}

Every cograph belongs to $\mathcal D$: a connected nonsingleton induced cograph is a join of two nonempty cographs, and every edge between the two join parts is dominating. The inclusion is strict, since $P_4\in\mathcal D$ but $P_4$ is not a cograph. The middle edge of $P_4$ is dominating, as is an appropriate edge in each of its smaller connected induced subgraphs. In particular, for arbitrary nonempty $H$,
\begin{equation}\label{eq:p4lex}
\lin(P_4\lex H)=2n+\lin(H).
\end{equation}
This shows that the cograph condition is sufficient but not necessary.

\begin{corollary}[Depth-preserving subgraphs]\label{cor:depthwitness}
Let $G$ be nonempty. If $G$ contains a subgraph $J\in\mathcal D$ with $\td(J)=\td(G)$, then equality holds in \eqref{eq:universal-linear-upper} for every nonempty $H$. In particular, this is true for every base graph $G$ of treedepth at most three.
\end{corollary}
\begin{proof}
The graph $J\lex H$ is a subgraph of $G\lex H$, so Theorem~\ref{thm:domlex} and monotonicity give
\[
 n(\td(G)-1)+\lin(H)=\lin(J\lex H)\le\lin(G\lex H).
\]
The opposite inequality is \eqref{eq:universal-linear-upper}. If $\td(G)=1$ or $2$, take $J=K_1$ or $J=K_2$, respectively. If $\td(G)=3$, then $G$ contains $K_3$ or $P_4$ as a subgraph. Indeed, a graph with neither subgraph is a star forest: it contains no cycle (a cycle of length at least four contains $P_4$), and a tree with no four-vertex path is a star. Such a forest has treedepth at most two. Both $K_3$ and $P_4$ belong to $\mathcal D$ and have treedepth three, so either is a suitable witness.
\end{proof}

\begin{corollary}[Factor-two inequality for exact bases]\label{cor:domfactor2}
Suppose $G$ has an edge and equality holds in \eqref{eq:universal-linear-upper} for $G$ and $H$. Then
\[
\td(G\lex H)\le 2\lin(G\lex H)-2.
\]
In particular, this holds for every $H$ when $G$ satisfies Theorem~\ref{thm:domlex} or Corollary~\ref{cor:depthwitness} and has an edge.
\end{corollary}
\begin{proof}
Put $a=n(\td(G)-1)\ge n$ and $\ell=\lin(H)\ge1$. Since $\td(H)\le n$, the exact formulas give $\td(G\lex H)=a+\td(H)\le a+n\le2a\le2(a+\ell)-2$.
\end{proof}
In particular, $K_2\lex H$ cannot violate the strengthened factor-two inequality, whatever the second factor is. The unrestricted inequality nevertheless fails by taking $G=K_1$ and a graph $H$ with $\td(H)>2\lin(H)-1$, whose existence follows from \cite{HodorMicek}.

\paragraph{Limit of the present characterisation.}
Taking $H=K_1$ in the universal equality shows that $\lin(G)=\td(G)$ is necessary. Theorem~\ref{thm:domlex} and Corollary~\ref{cor:depthwitness} give sufficient conditions strictly extending the original cograph result. We do not claim that these conditions are necessary, or that equality of the two parameters of the base alone is sufficient. For a general base, the upper bound in \eqref{eq:universal-linear-upper} is valid, but the fibre-deletion inequality alone cannot establish the reverse inequality.

\section{Bounds for individual graph products}
\subsection{Cartesian products}
Fixing a vertex $x\in V(H)$ gives a copy of $G$ in the Cartesian product, and fixing $u\in V(G)$ gives a copy of $H$.
\begin{theorem}\label{thm:cart}
For nonempty graphs $G$ and $H$,
\begin{align}
\max\{\lin(G),\lin(H)\}&\leq\lin(G\cart H),\\
\max\{\td(G),\td(H)\}&\leq\td(G\cart H)\notag\\
&\leq\min\{n\td(G),m\td(H)\}.
\end{align}
\end{theorem}
\begin{proof}
The lower bounds follow from the factor copies and Lemma~\ref{lem:mono}. The upper bound follows from Theorem~\ref{thm:general}.
\end{proof}
In particular, the complexity of the product is at least that of either factor, but it can be substantially greater.

\begin{theorem}[A general lower bound]\label{thm:cross}
If $G,H$ are connected and nonempty, then
\begin{equation}\label{eq:cross}
\td(G\cart H)\geq\min\{m,n\}.
\end{equation}
The same bound holds for the strong and lexicographic products.
\end{theorem}
\begin{proof}
For each $(u,x)\in V(G)\times V(H)$ consider the cross
\[
X_{u,x}=(\{u\}\times V(H))\cup(V(G)\times\{x\}).
\]
Each cross induces a connected subgraph, and any two crosses intersect. Let $T$ be an optimal elimination tree for $G\cart H$. Every connected vertex set has a unique vertex of minimum depth in $T$, which is an ancestor of all its vertices: otherwise a path inside the set between distinct branches would have to contain a shallower common ancestor. If two connected sets intersect, their minimum-depth vertices are both ancestors of a common vertex, and hence comparable. Choose a cross whose minimum-depth vertex has maximum depth among the crosses. The root-to-vertex chain ending at that vertex contains the minimum-depth vertex of every cross, and thus meets every cross.

However, fewer than $\min\{m,n\}$ vertices cannot meet every cross. Such a set misses at least one whole $G$-fibre and one whole $H$-fibre, and therefore misses their union. The root-to-vertex chain must have at least $\min\{m,n\}$ vertices. The height of $T$ gives the desired bound. The other products contain the Cartesian product and inherit the lower bound.
\end{proof}

\begin{theorem}[No factor-depth-only bound]\label{thm:nodepthfunction}
For each $\star\in\{\square,\times,\boxtimes,\circ\}$ there is no function $f:\mathbb N^2\to\mathbb N$ such that
\[
\td(G\star H)\leq f(\td(G),\td(H))
\]
for every pair of connected nonempty graphs $G,H$. This failure already occurs when both factors are stars. In particular, no universal additive estimate in the two factor treedepths is possible.
\end{theorem}
\begin{proof}
Take $G=H=S_t=K_{1,t}$ for $t\geq1$. Then $\td(S_t)=2$ for every $t$. Theorem~\ref{thm:cross} gives $\td(S_t\cart S_t)\geq t+1$; the same lower bound holds for the strong and lexicographic products.

For the direct product, write $0$ for the central vertex and
$1,\ldots,t$ for the leaves of each star. The vertex set
\[
X=\{(0,i):1\leq i\leq t\}\cup\{(j,0):1\leq j\leq t\}
\]
induces a copy of $K_{t,t}$: vertices within either displayed part are
pairwise nonadjacent, while every vertex in the first part is adjacent to
every vertex in the second. By monotonicity and
$\td(K_{t,t})=t+1$, we obtain
$\td(S_t\direct S_t)\geq t+1$. Since $t$ is arbitrary,
$f(2,2)$ cannot be finite.
\end{proof}
\begin{remark}
The obstruction is stronger than the failure of an additive estimate on large grids: here even the treedepths of the individual factors are fixed. Any replacement for \eqref{eq:improvedsym} must retain additional information, such as factor orders or another structural quantity that is unbounded on stars.
\end{remark}

\subsection{Strong products}
The strong product contains the Cartesian product as a spanning subgraph.
\begin{theorem}\label{thm:strong}
For nonempty graphs $G$ and $H$,
\begin{align}
\max\{\lin(G),\lin(H)\}&\leq\lin(G\cart H)\leq\lin(G\strong H),\\
\td(G\strong H)&\leq\min\{n\td(G),m\td(H)\}.
\end{align}
\end{theorem}
\begin{proof}
The lower bounds follow from monotonicity and Theorem~\ref{thm:cart}. The upper bound is a special case of Theorem~\ref{thm:general}.
\end{proof}
The additional diagonal edges can have a substantial effect. The next result determines the worst-case order of growth in terms of the two factor orders.
\begin{proposition}\label{prop:diagonalgap}
For $m,n\geq2$, define
\[
D(m,n)=\max_{|V(G)|=m,\,|V(H)|=n}\{\lin(G\strong H)-\lin(G\cart H)\}.
\]
Then
\[
\left\lfloor\frac m2\right\rfloor\left\lfloor\frac n2\right\rfloor
\leq D(m,n)\leq mn-1.
\]
In particular, $D(m,n)=\Theta(mn)$, uniformly for $m,n\geq2$.
\end{proposition}
\begin{proof}
The upper bound follows from $1\leq\lin(G\cart H)\leq\lin(G\strong H)\leq mn$. For the lower bound take $G=K_m$, $H=K_n$. Their strong product is $K_{mn}$. Partition each coordinate set into two parts as equally as possible and retain the two diagonal rectangles formed from corresponding parts. They have sizes $a=\lfloor m/2\rfloor\lfloor n/2\rfloor$ and $b=\lceil m/2\rceil\lceil n/2\rceil$, respectively. There are no Cartesian edges between these two rectangles, because their first and second coordinate sets are disjoint. Give each of the $mn-a-b$ other vertices a fresh colour. By the deletion inequality and the trivial bound of $b$ on the treedepth of the remaining components,
\[
\lin(K_m\cart K_n)\leq\td(K_m\cart K_n)\leq mn-a-b+b=mn-a.
\]
The gap is at least $a$. Since $\lfloor q/2\rfloor\geq q/3$ for integers $q\geq2$, the lower bound is at least $mn/9$.
\end{proof}

\subsection{Lexicographic products}
Each fibre $H_u=\{(u,x):x\in V(H)\}$ induces a copy of $H$. Choosing a fixed vertex $x\in V(H)$ also gives a copy of $G$.
\begin{theorem}\label{thm:lex}
For nonempty graphs $G$ and $H$,
\begin{align}
\max\{\lin(G),\lin(H)\}&\leq\lin(G\lex H),\\
\max\{\td(G),\td(H)\}&\leq\td(G\lex H)\leq n\td(G).
\end{align}
\end{theorem}
\begin{proof}
The lower bounds follow from the copies of the factors and Lemma~\ref{lem:mono}. The upper bound follows from Theorem~\ref{thm:general}.
\end{proof}
The exact treedepth is given by Corollary~\ref{cor:lexexact}; Theorem~\ref{thm:domlex} gives an exact linear formula for bases with hereditary dominating edges, and Corollary~\ref{cor:depthwitness} extends it further. Unlike the symmetric products, the lexicographic product generally depends on the order of its factors.

\subsection{Direct products and bipartite double covers}
The direct product does not, in general, contain a natural copy of either factor. The following observation gives a useful replacement.
\begin{lemma}\label{lem:cover}
If $H$ contains an edge $xy$, then $G\direct H$ contains an induced subgraph isomorphic to $G\direct K_2$.
\end{lemma}
\begin{proof}
Consider the vertex subset $V(G)\times\{x,y\}$. A vertex $(u,x)$ is adjacent to $(v,y)$ precisely when $uv\in E(G)$. There are no edges within either coordinate layer because the graphs are simple. Hence the induced subgraph is isomorphic to $G\direct K_2$.
\end{proof}
\begin{theorem}\label{thm:direct}
If both $G$ and $H$ contain at least one edge, then
\begin{equation}
\lin(G\direct H)\geq\max\{\lin(G\direct K_2),\lin(H\direct K_2)\}.
\end{equation}
The analogous lower bound holds for treedepth.
\end{theorem}
\begin{proof}
Apply Lemma~\ref{lem:cover} in both directions and use monotonicity.
\end{proof}
The bipartite case is particularly simple.
\begin{proposition}\label{prop:bip}
If $G$ is bipartite, then $G\direct K_2\cong G\cup G$ (a disjoint union of two copies). Consequently,
\[
\lin(G\direct K_2)=\lin(G),\qquad \td(G\direct K_2)=\td(G).
\]
\end{proposition}
\begin{proof}
Let $(A,B)$ be a bipartition of $G$. The vertices of $G\direct K_2$ split into two sets,
\[
(A\times\{0\})\cup(B\times\{1\}),\qquad
(A\times\{1\})\cup(B\times\{0\}).
\]
Each set induces a copy of $G$, with no edges between the two sets. The equalities follow because both parameters are determined by the maximum over connected components.
\end{proof}
Thus, if both factors are bipartite and each contains an edge, we obtain
\begin{equation}
\max\{\lin(G),\lin(H)\}\leq\lin(G\direct H).
\end{equation}
Theorem~\ref{thm:general} gives the upper bound
\begin{equation}
\td(G\direct H)\leq\min\{n\td(G),m\td(H)\}.
\end{equation}

For complete factors, the direct product is the complement of a rook graph. Hilaire et al.~\cite{Hilaire} prove the exact formula $\lin(K_m\direct K_n)=\td(K_m\direct K_n)=mn-\max\{m,n\}+1$ except when $m=n=2$, in which case both parameters are $2$. This earlier result complements the general bounds above and includes the bipartite double cover of a complete graph.

\section{Hamiltonian structure and unique colours}
We now turn to a method that is especially useful for obtaining lower bounds on linear chromatic numbers. The following arguments are based on the globally unique colour method in \cite{FathTabar}.
\begin{definition}
Let $\varphi$ be a linear colouring of $F$. A vertex is \emph{globally unique} if its colour occurs exactly once in the entire graph. Write $U_\varphi$ for the set of globally unique vertices and $s=|U_\varphi|$.
\end{definition}
\begin{lemma}\label{lem:unique}
Every linear colouring of a Hamiltonian graph with at least three vertices has at least two globally unique vertices.
\end{lemma}
\begin{proof}
Deleting one edge of a Hamiltonian cycle gives a spanning path. By linearity, it contains a colour appearing exactly once. Since the path spans the graph, its unique occurrence is globally unique. Let $u$ be that vertex. Deleting $u$ from the cycle leaves a spanning path of $F-u$. This path contains another uniquely occurring colour, distinct from the colour of $u$, which is absent from $F-u$. Its unique occurrence is therefore a second globally unique vertex of $F$.
\end{proof}
\begin{theorem}\label{thm:ham}
Let $F$ be a Hamiltonian graph of order $N\geq3$, and let $\varphi$ be an optimal linear colouring with $k$ colours and $s$ globally unique vertices. Then
\begin{equation}\label{eq:order}
N\leq s\,2^{k-s}.
\end{equation}
In particular,
\begin{equation}\label{eq:hamlog}
\lin(F)\geq1+\left\lceil\log_2 N\right\rceil.
\end{equation}
\end{theorem}
\begin{proof}
Delete the $s$ globally unique vertices from a Hamiltonian cycle. The remaining vertices form at most $s$ path segments. Each segment uses at most $k-s$ colours and hence has order at most $2^{k-s}-1$ by \eqref{eq:path}. Empty segments contribute zero. Therefore,
\[
N-s\leq s(2^{k-s}-1),
\]
which proves \eqref{eq:order}. Lemma~\ref{lem:unique} gives $s\geq2$, and $s/2^s\leq1/2$ for all such integers. Consequently $N\leq2^{k-1}$, proving \eqref{eq:hamlog}.
\end{proof}
\subsection{Application to graph products}
The preceding theorem is independent of the product operation. Whenever $G\star H$ is Hamiltonian,
\begin{equation}\label{eq:prodham}
\lin(G\star H)\geq1+\left\lceil\log_2(mn)\right\rceil.
\end{equation}
Hamiltonicity must be verified for the particular product. In particular, if $G\cart H$ is Hamiltonian, its spanning supergraphs $G\strong H$ and $G\lex H$ are Hamiltonian as well. A direct product, by contrast, may be disconnected even when both factors are connected.

\subsection{Critical-fragment packing and transversals}
\begin{definition}
For a graph $F$ and a positive integer $j$, let $\crit_j(F)$ be the family of nonempty connected subgraphs $J\subseteq F$ satisfying $\lin(J)\geq j$. The packing number $\nu_j(F)$ is the maximum number of pairwise vertex-disjoint members of $\crit_j(F)$. The transversal number $\tau_j(F)$ is the minimum size of a vertex set meeting every member of $\crit_j(F)$.
\end{definition}
We call a member of $\crit_j(F)$ a $j$-critical fragment. Here ``critical'' denotes a colouring threshold and does not imply inclusion-minimality, as in \cite{FathTabar}.
\begin{theorem}\label{thm:pack}
Let $F$ be a nonempty connected graph with an optimal linear colouring using $k$ colours and having $s\geq1$ globally unique vertices. For every integer $0\leq r<s$,
\begin{equation}\label{eq:pack}
1\leq\nu_{k-r}(F)\leq\left\lfloor\frac{s}{s-r}\right\rfloor,
\qquad \tau_{k-r}(F)\leq r+1.
\end{equation}
In particular,
\begin{equation}\label{eq:packexact}
\nu_k(F)=\tau_k(F)=1.
\end{equation}
If in addition $F-X$ is nonempty and connected for every $X\subseteq V(F)$ with $|X|\leq r$, then
\begin{equation}\label{eq:tauexact}
\tau_{k-r}(F)=r+1.
\end{equation}
If $s>2r$, then $\nu_{k-r}(F)=1$. In particular, Hamiltonian graphs satisfy $\tau_{k-1}=2$ and those with $s\geq3$ satisfy $\nu_{k-1}=1$.
\end{theorem}
\begin{proof}
Fix the optimal colouring and let $U$ denote its set of globally unique vertices. If $J\in\crit_{k-r}(F)$, the restriction of the colouring to $J$ uses at least $k-r$ colours. Thus at most $r$ of the $s$ globally unique colours can be absent, giving $|V(J)\cap U|\geq s-r$.

If $J_1,\ldots,J_p$ are pairwise vertex-disjoint members of $\crit_{k-r}(F)$, their intersections with $U$ are disjoint. Hence $p(s-r)\leq s$, proving the packing upper bound. The lower bound follows because $F$ itself is a member of the family. For the transversal number, choose any $r+1$ vertices of $U$. Every critical fragment contains at least $s-r$ vertices of $U$ and must meet the chosen set. This proves \eqref{eq:pack}.

For $r=0$, every member of $\crit_k(F)$ contains every globally unique vertex. Since $U$ is nonempty, a single vertex of $U$ meets every such fragment, and both parameters equal one.

Under the additional connectivity hypothesis, take any set $X$ of at most $r$ vertices. By \eqref{eq:delete}, $\lin(F-X)\geq k-|X|\geq k-r$. Since $F-X$ is connected and nonempty, it belongs to $\crit_{k-r}(F)$ and avoids $X$. Thus no set of at most $r$ vertices is a transversal. Together with \eqref{eq:pack} this proves \eqref{eq:tauexact}. If $s>2r$, then $1\leq s/(s-r)<2$, proving the packing equality. The Hamiltonian special cases follow from 2-connectivity and Lemma~\ref{lem:unique}.
\end{proof}
\begin{remark}
Hamiltonicity is sufficient for the existence of at least two globally unique colours, but the packing argument itself only requires the stated optimal colouring. The additional connectivity condition is guaranteed when $r<\kappa(F)$, where $\kappa(F)$ is vertex connectivity. This separates the colouring hypothesis from the connectivity hypothesis and gives exact transversal values for higher thresholds, not only $k-1$.
\end{remark}

\section{Cartesian grid graphs and exact examples}
One of the most accessible families of Cartesian products is $P_m\cart P_n$, the rectangular grid. Its structure makes it possible to obtain general estimates and exact values in small cases.

\subsection{General bounds for rectangular grids}
\begin{theorem}\label{thm:grid}
For positive integers $m,n$,
\begin{align}
\left\lceil\log_2(mn+1)\right\rceil&\leq\lin(P_m\cart P_n),\label{eq:gridlower}\\
\td(P_m\cart P_n)&\leq\min\left\{n\left\lceil\log_2(m+1)\right\rceil,\right.\notag\\[-2pt]
&\hspace{35mm}\left.m\left\lceil\log_2(n+1)\right\rceil\right\}.\label{eq:gridupper}
\end{align}
\end{theorem}
\begin{proof}
The rectangular grid has a spanning path: traverse consecutive rows alternately from left to right and from right to left. By monotonicity and \eqref{eq:path},
\[
\lin(P_m\cart P_n)\geq\lin(P_{mn})=\left\lceil\log_2(mn+1)\right\rceil.
\]
For the upper bound, apply Theorem~\ref{thm:general} in both coordinate directions and use \eqref{eq:path} for the treedepths of the two factors.
\end{proof}
\begin{corollary}\label{cor:gridham}
Suppose that $m,n\geq2$ and at least one of $m,n$ is even. Then
\begin{equation}
\lin(P_m\cart P_n)\geq1+\left\lceil\log_2(mn)\right\rceil.
\end{equation}
\end{corollary}
\begin{proof}
Without loss of generality assume $m$ is even. Reserve the first column and traverse the remaining columns of each row in alternating directions, beginning at the second vertex of the first row. After the last row, the path ends next to the first column. Join its ends by traversing the reserved column from bottom to top. This constructs a Hamiltonian cycle, so Theorem~\ref{thm:ham} applies.
\end{proof}

\begin{corollary}[Square grids]\label{cor:squaregrowth}
There exists an absolute constant $c>0$ such that for every $q\geq1$,
\[
cq\leq\lin(P_q\cart P_q)\leq\td(P_q\cart P_q)\leq3q.
\]
\end{corollary}
\begin{proof}
A square grid is itself a square pseudogrid, so the lower bound follows from the pseudogrid theorem of Bose et al.~\cite{Bose}. For the upper bound, delete a median column of $P_q\cart P_q$ at cost $q$, and then a median row in each remaining rectangle at cost at most $\lfloor q/2\rfloor$ on any branch of the elimination forest. Each remaining component is contained in a square grid of side $\lfloor q/2\rfloor$. With the empty grid assigned treedepth zero, induction yields
\[
\td(P_q\cart P_q)\leq q+\lfloor q/2\rfloor+3\lfloor q/2\rfloor\leq3q.
\]
\end{proof}
Thus both parameters have order $\Theta(q)$ on square grids; a Hamiltonian lower bound alone gives only logarithmic growth. The ranking literature contains additional and sharper estimates for rectangular grids \cite{Alpert,Chen}.

\subsection{Exact values for two small products}
We begin with the smallest nontrivial grid.
\begin{proposition}\label{prop:small1}
$\lin(P_2\cart P_2)=\td(P_2\cart P_2)=3$.
\end{proposition}
\begin{proof}
We have $P_2\cart P_2\cong C_4$. By Theorem~\ref{thm:ham}, $\lin(C_4)\geq1+\lceil\log_2 4\rceil=3$. Deleting one vertex from $C_4$ leaves $P_3$, so \eqref{eq:delete} gives $\td(C_4)\leq1+\td(P_3)=3$. The result follows from \eqref{eq:basic}.
\end{proof}
The next example is a six-vertex ladder.
\begin{proposition}\label{prop:small2}
$\lin(P_2\cart P_3)=\td(P_2\cart P_3)=4$.
\end{proposition}
\begin{proof}
The graph $P_2\cart P_3$ is Hamiltonian and has six vertices. Thus Theorem~\ref{thm:ham} gives $\lin(P_2\cart P_3)\geq1+\lceil\log_2 6\rceil=4$. On the other hand, Theorem~\ref{thm:general} gives
\[
\td(P_2\cart P_3)\leq\min\{3\td(P_2),2\td(P_3)\}=4.
\]
Consequently, $4\leq\lin(P_2\cart P_3)\leq\td(P_2\cart P_3)\leq4$.
\end{proof}

\subsection{Connections with known benchmark graphs}
Two examples from the motivating fullerene study are particularly relevant here. The cube can be written as $Q_3=K_2\cart K_2\cart K_2$, and the hexagonal prism is $C_6\cart K_2$. Exact computations reported by Fath-Tabar \cite{FathTabar} give
\begin{equation}
\lin(Q_3)=\td(Q_3)=5,\qquad
\lin(C_6\cart K_2)=\td(C_6\cart K_2)=6.
\end{equation}
These values are reproduced in Table~\ref{tab:bench} for comparison with the two analytically established examples. The computational results are taken from the supplied manuscript, rather than from a new exhaustive search performed for this work.
\begin{table}[htbp]
\centering
\caption{Exact values for selected Cartesian products.}
\label{tab:bench}
\begin{tabular}{lrrrl}
\toprule
Graph & Order & $\lin$ & $\td$ & Basis \\
\midrule
$P_2\cart P_2$ & 4 & 3 & 3 & Proposition~\ref{prop:small1} \\
$P_2\cart P_3$ & 6 & 4 & 4 & Proposition~\ref{prop:small2} \\
$K_2\cart K_2\cart K_2$ & 8 & 5 & 5 & \cite{FathTabar} \\
$C_6\cart K_2$ & 12 & 6 & 6 & \cite{FathTabar} \\
\bottomrule
\end{tabular}
\end{table}
These examples provide useful benchmark values for testing improved estimates for iterated Cartesian products. Their equality of linear and centred chromatic numbers should not be taken as evidence of a universal identity without further analysis.

\subsection{An exact algorithm for rectangular grids}\label{sec:algorithm}
The bounds above do not give a closed formula for the linear chromatic number of an arbitrary grid. They do, however, provide initial search limits for an exact finite procedure. The crucial observation is that the order of the vertices along a path is irrelevant to the unique-colour condition once its vertex set is known.

Let $R=P_m\cart P_n$, $N=mn$, and $S\subseteq V(R)$. For $v\in S$, let $D(S,v)$ be a Boolean variable. Define
\begin{equation}\label{eq:dp}
D(S,v)=\begin{cases}
1,& S=\{v\},\\
\displaystyle\bigvee_{u\in N_R(v)\cap(S\setminus\{v\})}
D(S\setminus\{v\},u),& |S|\geq2,
\end{cases}
\end{equation}
where $N_R(v)$ is the neighbourhood of $v$ and an empty disjunction is false. Put
\[
\mathcal P(R)=\{S\subseteq V(R):S\ne\varnothing,\ \exists v\in S\text{ with }D(S,v)=1\}.
\]
\begin{theorem}\label{thm:exactalgorithm}
For every rectangular grid $R$,
\begin{equation}\label{eq:partition}
\begin{split}
\lin(R)=\min\{k:\ &V(R)=C_1\mathbin{\dot\cup}\cdots\mathbin{\dot\cup}C_k,\\
& C_i\ne\varnothing\ (1\leq i\leq k),\\
& \forall S\in\mathcal P(R)\ \exists i:\ |S\cap C_i|=1\}.
\end{split}
\end{equation}
In particular, \eqref{eq:dp} and an exhaustive search over canonical set partitions give an exact algorithm for all $m,n$.
\end{theorem}
\begin{proof}
Induction on $|S|$ shows that $D(S,v)=1$ precisely when the induced graph $R[S]$ has a Hamiltonian path ending at $v$. Indeed, a path of order at least two ending at $v$ has a predecessor $u$ adjacent to $v$; deleting $v$ gives the smaller instance in \eqref{eq:dp}. Conversely, appending $v$ to any such smaller path gives the required path. Therefore $\mathcal P(R)$ is exactly the family of nonempty vertex sets of simple paths of $R$.

A partition of $V(R)$ is a linear colouring if and only if each such vertex set meets at least one colour class in exactly one vertex. This is the condition in \eqref{eq:partition}. Minimising the number of nonempty classes gives the claimed equality. The search terminates because the partition into $N$ singleton classes is always feasible.
\end{proof}

The Boolean table can be constructed in $O(N^2 2^N)$ time and $O(N2^N)$ bits of storage by testing all possible endpoints and predecessors. The subsequent search is exponential or worse in $N$; a simple upper bound is $B_N$ candidate partitions, where $B_N$ is the $N$th Bell number. Hence the theorem gives an exact computational characterisation, not a closed-form expression or an efficient algorithm for large grids.

For comparison, treedepth is computed independently by the standard recurrence
\begin{equation}\label{eq:tdrec}
\td(R[S])=\begin{cases}
0,&S=\varnothing,\\
\displaystyle\max_{C\in\mathcal C(R[S])}\td(C),&R[S]\text{ disconnected},\\
\displaystyle 1+\min_{v\in S}\td(R[S\setminus\{v\}]),&R[S]\text{ connected},
\end{cases}
\end{equation}
where $\mathcal C$ denotes the set of connected components. The connected case follows by choosing the root of an optimal elimination tree and, conversely, putting a chosen vertex above an optimal forest for the remaining graph. A memoised subset implementation uses at most $2^N$ states.

\subsection{Exhaustive computations and reproducibility}\label{sec:computations}
We implemented both recurrences in C++17 and enumerated canonical colour partitions in row-major vertex order. At each step, a vertex may receive an existing colour or the next unused colour. Adjacent vertices cannot receive the same colour. A partial colouring is rejected whenever a completely assigned path vertex set lacks a uniquely occurring colour. These rejection rules are necessary for linearity and cannot discard a valid extension. Thus exhaustion of all branches for a given colour budget proves infeasibility. The search starts from the path or Hamiltonian lower bound and ends no later than the independently computed treedepth. The first feasible budget is the exact linear chromatic number.

Table~\ref{tab:grids-exact} reports all tested instances with both dimensions at least two. The cases $m=1$ are covered by the exact path formula \eqref{eq:path}. The counts in the fourth column refer to distinct nonempty vertex sets of simple paths, not to the number of distinct path orderings. The last column gives one optimal linear colouring, with colours numbered from zero and read row by row. The witnesses and the reported values should be accompanied by the implementation, machine-readable data, and search logs in a supplementary reproducibility package.

\begin{table}[htbp]
\centering
\caption{Exact results for the tested rectangular grids.}
\label{tab:grids-exact}
\small
\begin{tabular}{@{}lrrrl@{}}
\toprule
Grid dimensions & $\lin$ & $\td$ & $|\mathcal P(R)|$ & Optimal witness \\
\midrule
$2\times 2$ & 3 & 3 & 13 & \texttt{0112} \\
$2\times 3$ & 4 & 4 & 38 & \texttt{010203} \\
$2\times 4$ & 4 & 4 & 94 & \texttt{01022030} \\
$2\times 5$ & 5 & 5 & 213 & \texttt{0102020304} \\
$2\times 6$ & 5 & 5 & 459 & \texttt{010201304030} \\
$2\times 7$ & 6 & 6 & 960 & \texttt{01020103040305} \\
$2\times 8$ & 6 & 6 & 1972 & \texttt{0102010330403050} \\
$3\times 3$ & 5 & 5 & 171 & \texttt{010203040} \\
$3\times 4$ & 6 & 6 & 671 & \texttt{010220300405} \\
$3\times 5$ & 6 & 6 & 2454 & \texttt{010202030404050} \\
$4\times 4$ & 7 & 7 & 4292 & \texttt{0102203004055060} \\
\bottomrule
\end{tabular}
\end{table}

The two parameters agree in every tested instance. This is suggestive, but the table does not establish equality for all grids. It is worth noting that a Hamiltonian lower bound alone does not always determine the answer: for instance, the $4\times4$ grid requires seven colours, whereas \eqref{eq:hamlog} gives only five.

\begin{remark}\label{rem:gridstatus}
The exact grid-colouring problem is answered algorithmically by Theorem~\ref{thm:exactalgorithm}, and exactly on the tested finite range by Table~\ref{tab:grids-exact}. The closed-form problem for general $m,n$ is not resolved here.
\end{remark}

\section{The strengthened inequality for Cartesian products}\label{sec:strengthened}
We now examine whether the structural inequality suggested by the motivating fullerene study extends to Cartesian products:
\begin{equation}\label{eq:target}
\td(G\cart H)\leq 2\lin(G\cart H)-1.
\end{equation}
The answer depends strongly on the class of factors. We first explain the obstruction to a universal statement and then establish positive results for specific product families.

\subsection{Failure for arbitrary factors}
\begin{theorem}\label{thm:failure}
There exist finite nonempty graphs $G,H$ such that
\[
\td(G\cart H)>2\lin(G\cart H)-1.
\]
\end{theorem}
\begin{proof}
Hodor and Micek \cite{HodorMicek} establish a superlinear separation between treedepth and the linear chromatic number for general graphs. In particular, there exists a graph $G$ with $\td(G)>2\lin(G)-1$. Taking $H=K_1$ and using $G\cart K_1\cong G$ proves the assertion.
\end{proof}
\begin{remark}
The counterexample is an existence argument based on the cited separation theorem. It does not settle the question when both factors are required to be connected and have at least two vertices, or when both are trees. One may also take $H$ to be an edgeless graph of any positive order, since the product is then a disjoint union of copies of $G$. This does not produce a connected product with two nontrivial connected factors.
\end{remark}

\subsection{An unconditional result for ladders}
\begin{theorem}\label{thm:ladder}
For every positive integer $n$,
\[
\td(P_2\cart P_n)\leq2\lin(P_2\cart P_n)-1.
\]
In fact,
\begin{equation}\label{eq:ladderstrong}
\td(P_2\cart P_n)\leq2\lin(P_2\cart P_n)-2.
\end{equation}
\end{theorem}
\begin{proof}
Write $L_n=P_2\cart P_n$ and $k=\lin(L_n)$. If $n=1$, then $L_n\cong K_2$, so both colouring parameters equal two, proving both statements.

For $n\geq2$, the ladder admits a Hamiltonian cycle, and Corollary~\ref{cor:gridham} gives
\[
k\geq1+\lceil\log_2(2n)\rceil=2+\lceil\log_2 n\rceil.
\]
Deleting the two vertices of a median column leaves at most two ladders, each having at most $\lfloor n/2\rfloor$ columns. By \eqref{eq:delete}, or directly by Theorem~\ref{thm:grid},
\[
\td(L_n)\leq2\lceil\log_2(n+1)\rceil.
\]
Since $\lceil\log_2(n+1)\rceil\leq1+\lceil\log_2 n\rceil$, we obtain
\[
\td(L_n)\leq 2+2\lceil\log_2 n\rceil\leq2k-2.
\]
This is \eqref{eq:ladderstrong} and implies the stated inequality.
\end{proof}
\begin{corollary}
Both colouring parameters of $P_2\cart P_n$ grow as $\Theta(\log(n+1))$. The strengthened inequality also holds for products with a one-vertex path factor, since $P_1\cart P_n\cong P_n$ and \eqref{eq:path} applies.
\end{corollary}

\subsection{A sufficient condition for products with a two-vertex factor}
\begin{proposition}\label{prop:treecondition}
Let $G$ be a nonempty graph. Then
\[
\td(P_2\cart G)\leq2\td(G).
\]
If $\lin(P_2\cart G)\geq\td(G)+1$, then
\[
\td(P_2\cart G)\leq2\lin(P_2\cart G)-2.
\]
\end{proposition}
\begin{proof}
The first bound is Theorem~\ref{thm:general} with a two-vertex second factor. Substitution of the additional hypothesis into this bound proves the second claim.
\end{proof}
This proposition applies in particular to trees $G=T$. Its additional hypothesis is not proved here for arbitrary trees, so it must not be interpreted as an unconditional theorem for products of two trees.

\subsection{A criterion based on colour multiplicities}
The following observation provides another potential route towards the strengthened inequality. It is a generalisation of the sufficient condition discussed in the motivating manuscript \cite{FathTabar}.
\begin{proposition}\label{prop:multiplicity}
Suppose that an optimal linear colouring of a nonempty graph $F$ uses $k$ colours, has $s\geq1$ globally unique vertices, and every nonempty connected induced subgraph of $F-U_\varphi$ has a colour appearing either once or twice in that subgraph. Then
\[
\td(F)\leq2k-s\leq2k-1.
\]
\end{proposition}
\begin{proof}
More generally, any graph with a colouring using at most $r$ colours and satisfying the stated multiplicity condition on every connected induced subgraph has treedepth at most $2r$. We prove this by induction on $r$. The empty graph gives the base case. In each nonempty component, delete all occurrences of a colour that appears once or twice there. Every remaining component has at most $r-1$ colours and inherits the condition. Applying induction and \eqref{eq:delete} gives treedepth at most $2+2(r-1)=2r$. Now apply this assertion to $F-U_\varphi$, which uses $k-s$ colours, and delete the $s$ globally unique vertices first. The resulting bound is $s+2(k-s)=2k-s$.
\end{proof}
For Hamiltonian graphs the hypothesis $s\geq1$ is automatic, and in fact $s\geq2$ by Lemma~\ref{lem:unique}. What remains to be established is the multiplicity condition for suitable optimal colourings of product families.

\section{Conclusion}
The four standard products share a common vertex set but have quite different elimination behaviour. The substitution recurrence in Theorem~\ref{thm:substitution} resolves treedepth for lexicographic products exactly and improves the common upper bound for the other products. The join identity determines the linear chromatic number for cograph bases, and the dominating-edge lemma gives an exact recurrence for arbitrary substitutions on a strictly larger class. The formula also holds for every base of treedepth at most three and gives a stronger factor-two inequality when the base has an edge, regardless of the second factor.

The earlier question of an unrestricted additive bound in the factor treedepths has a negative answer in a stronger form: both factor treedepths can be fixed at two while the product treedepth grows without bound, for each of the four products. The diagonal-edge comparison has worst-case order $mn$, and the critical-fragment estimates distinguish the role of global colour multiplicities from that of vertex connectivity. For grids, exact finite computation and pseudogrid-based estimates are complementary: the former gives concrete values, whereas the latter controls growth beyond the feasible computational range.

The factor-two inequality is false in general, but its validity for Cartesian products of trees and the equality of the two parameters for rectangular grids are not established here. Our results suggest that these restricted families, rather than unrestricted products, are the appropriate setting for a more precise comparison.

\paragraph{Scope and reproducibility.} The Hamiltonian arguments follow the motivating manuscript, the composition result is situated in the earlier ranking literature, and the product-specific proofs are supplied in full without a claim of priority. The supplied C++17 source and CSV data permit reproduction of the finite grid experiments. A complete priority search and independent mathematical review remain necessary before submission.

\section{Three remaining research questions}\label{sec:questions}
We retain three questions that are directly connected with the proved results. They are open within this study; their status in the complete published literature requires continued verification.

\subsection*{Question 1. Exact linear colouring of rectangular grids}
Determine $\lin(P_m\cart P_n)$ for arbitrary $m,n$. In particular, decide whether
\[
\lin(P_m\cart P_n)=\td(P_m\cart P_n)\qquad(m,n\geq1).
\]
The path case and the tested instances in Table~\ref{tab:grids-exact} satisfy equality, but this finite evidence does not establish a general theorem. A structural recursion exploiting separators and path constraints would be more informative than unrestricted enumeration.

\subsection*{Question 2. A factor-two bound for products of trees}
For nonempty trees $T_1,T_2$, does
\[
\td(T_1\cart T_2)\leq2\lin(T_1\cart T_2)-1
\]
hold? Theorem~\ref{thm:ladder} proves the assertion for ladders, but the general tree-product case remains unresolved here. The multiplicity criterion of Proposition~\ref{prop:multiplicity} provides one sufficient condition to investigate.

\subsection*{Question 3. Linear colourings of general lexicographic products}
Is the necessary condition $\lin(G)=\td(G)$ sufficient to guarantee that
\[
\lin(G\lex H)=|V(H)|(\td(G)-1)+\lin(H)
\]
for every nonempty graph $H$? Theorem~\ref{thm:domlex} and Corollary~\ref{cor:depthwitness} settle the assertion for bases with hereditary dominating edges and those having a depth-preserving subgraph in that class, in particular all bases of treedepth at most three. The unrestricted converse remains unresolved in this study. If the necessary condition is not sufficient, determine a structural characterisation of the exact bases.

\section*{Declarations}
\subsection*{Conflict of interest}
The authors do not have any financial or non-financial interests that are directly or
indirectly related to the work submitted for publication.

\subsection*{Data Availability} 
No data were used for the research described in this article.

\subsection*{Funding} 
The authors declare that no funds, grants, or other support were received during the preparation of this manuscript.

\subsection*{Author contributions}
Both authors contributed to the study conception and design. 

G.~H. Fath-Tabar: conceptualization, methodology, formal analysis, writing--original draft, project administration.

S. Alikhani: conceptualization, investigation, formal analysis, writing--review and editing, validation.

Both authors read and approved the final manuscript.


\begin{thebibliography}{99}
\bibitem{Alpert} H. Alpert, Rank numbers of grid graphs, \emph{Discrete Mathematics} 310 (2010), 3324--3333. \href{https://doi.org/10.1016/j.disc.2010.07.022}{doi:10.1016/j.disc.2010.07.022}.
\bibitem{Bose} P. Bose, V. Dujmovi\'{c}, H. Houdrouge, M. Javarsineh and P. Morin, Linear versus centred colouring via pseudogrids, \emph{Journal of Graph Theory} 113 (2026), 448--461. \href{https://doi.org/10.1002/jgt.70072}{doi:10.1002/jgt.70072}.
\bibitem{Chang} C.-W. Chang, D. Kuo and H.-C. Lin, Ranking numbers of graphs, \emph{Information Processing Letters} 110 (2010), 711--716. \href{https://doi.org/10.1016/j.ipl.2010.05.025}{doi:10.1016/j.ipl.2010.05.025}.
\bibitem{Chen} S. Chen, On the rank number of grid graphs, arXiv preprint, 2012. \href{https://arxiv.org/abs/1208.1814}{arXiv:1208.1814}.
\bibitem{FathTabar} G.~H. Fath-Tabar, \emph{Linear and Centred Colourings of $(4,6)$-Fullerene Graphs: Hamiltonian Structure, Critical Fragments, and Treedepth}, unpublished manuscript.
\bibitem{Hammack} R. Hammack, W. Imrich and S. Klav\v{z}ar, \emph{Handbook of Product Graphs}, 2nd ed., CRC Press, Boca Raton, 2011.
\bibitem{Hilaire} C. Hilaire, M. Krnc, M. Milani\v{c} and J.-F. Raymond, Linear colorings of graphs, \emph{European Journal of Combinatorics} 135 (2026), 104374. \href{https://doi.org/10.1016/j.ejc.2026.104374}{doi:10.1016/j.ejc.2026.104374}.
\bibitem{HodorMicek} J. Hodor and P. Micek, \emph{Superlinear separation between linear and centered colorings}, arXiv:2608.18620 [math.CO], 2026.
\bibitem{Kun} J. Kun, M.~P. O'Brien, M. Pilipczuk and B.~D. Sullivan, Polynomial Treedepth Bounds in Linear Colorings, \emph{Algorithmica} 83 (2021), 361--386. \href{https://doi.org/10.1007/s00453-020-00760-0}{doi:10.1007/s00453-020-00760-0}.
\bibitem{Nesetril} J. Ne\v{s}et\v{r}il and P. Ossona de Mendez, Tree-depth, subgraph colouring and homomorphism bounds, \emph{European Journal of Combinatorics} 27 (2006), 1022--1041. \href{https://doi.org/10.1016/j.ejc.2005.01.010}{doi:10.1016/j.ejc.2005.01.010}.
\end{thebibliography}
\end{document}